\documentclass[11pt]{amsart}
\usepackage{amssymb,mathtools,fullpage,aliascnt,eucal}
\usepackage[dvipsnames]{xcolor}
\usepackage[hypertexnames=false]{hyperref}
\usepackage[capitalize,nameinlink,noabbrev,nosort]{cleveref}
\hypersetup{
  colorlinks=true,
  allcolors=RedViolet
}
\DeclareFontEncoding{OT2}{}{}
\DeclareFontSubstitution{OT2}{cmr}{m}{n}
\DeclareFontFamily{OT2}{cmr}{\hyphenchar\font45 }
\DeclareFontShape{OT2}{cmr}{m}{n}{
<5><6><7><8><9>gen*wncyr
<10><10.95><12><14.4><17.28><20.74><24.88>wncyr10}{}
\DeclareFontShape{OT2}{cmr}{b}{n}{
<5><6><7><8><9>gen*wncyb
<10><10.95><12><14.4><17.28><20.74><24.88>wncyb10}{}
\DeclareMathAlphabet{\mathcyr}{OT2}{cmr}{m}{n}
\SetMathAlphabet{\mathcyr}{bold}{OT2}{cmr}{b}{n}
\theoremstyle{plain}
\newtheorem{theorem}{Theorem}[section]

\newtheorem*{claim}{Claim}

\newaliascnt{proposition}{theorem}
\newtheorem{proposition}[proposition]{Proposition}
\aliascntresetthe{proposition}

\newaliascnt{lemma}{theorem}
\newtheorem{lemma}[lemma]{Lemma}
\aliascntresetthe{lemma}

\newaliascnt{corollary}{theorem}
\newtheorem{corollary}[corollary]{Corollary}
\aliascntresetthe{corollary}

\theoremstyle{definition}
\newaliascnt{definition}{theorem}
\newtheorem{definition}[definition]{Definition}
\aliascntresetthe{definition}
\numberwithin{equation}{section}
\DeclareMathOperator{\Const}{Const}
\newcommand{\dep}{\mathrm{dep}}
\newcommand{\calH}{\mathcal{H}}
\newcommand{\bh}{\boldsymbol{h}}
\newcommand{\rH}{\mathrm{H}}
\newcommand{\bbI}{\mathbb{I}}
\newcommand{\bk}{\boldsymbol{k}}
\newcommand{\bl}{\boldsymbol{l}}
\newcommand{\bbQ}{\mathbb{Q}}
\newcommand{\bbR}{\mathbb{R}}
\newcommand{\sh}{\mathbin{\mathcyr{sh}}}
\DeclareMathOperator{\Span}{span}
\newcommand{\bv}{\boldsymbol{v}}
\newcommand{\wt}{\mathrm{wt}}
\newcommand{\sfw}{\mathsf{w}}
\newcommand{\bbZ}{\mathbb{Z}}
\newcommand{\calZ}{\mathcal{Z}}
\begin{document}
\title{Hirose's refinement of Brown's theorem: an exposition}
\author{Shin-ichiro Seki}
\address{Nagahama Institute of Bio-Science and Technology, 1266 Tamura-cho, Nagahama, Shiga, 526-0829, Japan}
\email{s\_seki@nagahama-i-bio.ac.jp}
\begin{abstract}
In this exposition, we present self-contained proofs of two fundamental results in the theory of multiple zeta values, namely the dimension bound due to Terasoma and Deligne--Goncharov and Brown's theorem on Hoffman indices.
Our proofs are based on Hirose's approach and require neither the theory of mixed Tate motives nor even calculus.
In particular, we make no use of the iterated integral representation of multiple zeta values.
\end{abstract}
\maketitle
\section{Introduction}
We call a tuple $\bk=(k_1,\dots,k_r)$ of positive integers an \emph{index} and define its \emph{weight} $\wt(\bk)$ and \emph{depth} $\dep(\bk)$ by $\wt(\bk)\coloneqq k_1+\cdots+k_r$ and $\dep(\bk)\coloneqq r$, respectively.
We denote the set of all indices by $\bbI$.
For a positive integer $k$, we define the sets of \emph{admissible indices} and \emph{Hoffman indices} of weight $k$ by
\[
\bbI_k\coloneqq\{\bk=(k_1,\dots,k_r)\in\bbI : k_r\geq 2, \wt(\bk)=k\}
\]
and
\[
\bbI_k^{\rH}\coloneqq\{\bk=(k_1,\dots, k_r)\in\bbI : k_1,\dots, k_r\in\{2,3\}, \wt(\bk)=k\},
\]
respectively.
For an admissible index $\bk=(k_1,\dots,k_r)$, we define the \emph{multiple zeta value} $\zeta(\bk)$ by
\[
\zeta(\bk)\coloneqq\sum_{0<n_1<\cdots<n_r}\frac{1}{n_1^{k_1}\cdots n_r^{k_r}}.
\]
For convenience, we set $\bbI_0=\bbI_0^{\rH}=\{\varnothing\}$ and $\zeta(\varnothing)=1$.
We define the $\bbZ$-modules generated by the multiple zeta values associated with admissible indices and Hoffman indices of weight $k$, respectively,~by
\[
\calZ_k\coloneqq\Span_{\bbZ}\{\zeta(\bk) : \bk\in\bbI_k\},\qquad \calZ_k^{\rH}\coloneqq\Span_{\bbZ}\{\zeta(\bk) : \bk\in\bbI_k^{\rH}\}.
\]
We define the sequence $(d_k)_{k\geq 0}$ by $d_0=1$, $d_1=0$, $d_2=1$, and $d_k=d_{k-2}+d_{k-3}$ for $k\geq 3$.
Zagier \cite{Zagier1994} conjectured that $\dim_{\bbQ}(\calZ_k\otimes_{\bbZ}\bbQ)=d_k$ for all $k\geq 0$.
Towards this conjecture, Terasoma and Deligne--Goncharov independently established the following upper bound.
\begin{theorem}[Terasoma \cite{Terasoma2002}, Deligne--Goncharov \cite{DeligneGoncharov2005}]\label{thm:TDG}
For every $k\geq 0$, we have
\[
\dim_{\bbQ}(\calZ_k\otimes_{\bbZ}\bbQ)\leq d_k.
\]
\end{theorem}
On the other hand, Hoffman \cite[Conjecture C]{Hoffman1997} conjectured that every multiple zeta value can be expressed as a $\bbQ$-linear combination of multiple zeta values associated with Hoffman indices of the same weight.
This conjecture was proved by Brown.
\begin{theorem}[Brown \cite{Brown2012}]\label{thm:Brown}
For every $k\geq 0$, we have $\calZ_k\otimes_{\bbZ}\bbQ=\calZ_k^{\rH}\otimes_{\bbZ}\bbQ$.
\end{theorem}
Since $\#\bbI_k^{\rH}=d_k$, this result strengthens \cref{thm:TDG}.

Although \cref{thm:TDG,thm:Brown} are central results in the theory of multiple zeta values, a full understanding of their proofs has long required substantial background.
Indeed, the original proofs rely on the theory of mixed Tate motives and, in particular, on Borel's computation of the ranks of algebraic $K$-groups.
In their textbook \cite{BurgosGilFresan}, which runs to over 500 pages, Burgos Gil and Fres\'an introduce \cref{thm:TDG,thm:Brown} with the words ``The goal of these notes is to give a reasonably self-contained proof of the following results towards Zagier's conjecture.''
They also note, however, that ``Unfortunately, Borel's theorem about the $K$-theory of number fields is used as a black box.''

Against this background, Hirose gave a remarkably elementary proof of the following refinement of \cref{thm:Brown}.
A motivic version of this refinement was conjectured by Hirose and Sato \cite[Remark~15]{HiroseSatoBlock}.
Here, $\bbZ_{(2)}\coloneqq\{a/b\in\bbQ : a, b\in \bbZ, b\equiv 1 \pmod{2}\}$.
\begin{theorem}[Hirose \cite{Hirose}]\label{thm:Hirose}
For every $k\geq 0$, we have $\calZ_k\otimes_{\bbZ}\bbZ_{(2)}=\calZ_k^{\rH}\otimes_{\bbZ}\bbZ_{(2)}$.
\end{theorem}
His proof dispenses entirely with the theory of mixed Tate motives and relies on the theory of confluence relations developed by Hirose and Sato.
Although Hirose's paper \cite{Hirose} is only ten pages long, it builds on the paper \cite{HiroseSato2019} on confluence relations, which in turn relies on \cite{HiroseIwakiSatoTasaka2019} and \cite{HiroseSato2020}.

The aim of this exposition is to give a detailed, self-contained proof of \cref{thm:TDG,thm:Brown} based on Hirose's method, as an alternative to the treatment in \cite{BurgosGilFresan}.
In fact, we prove the stronger result \cref{thm:Hirose}.
Even taking into account all the earlier work on which it relies, Hirose's proof is already dramatically shorter than the original proofs.
Our treatment differs from Hirose's in two respects.

First, we give a direct proof of the confluence relations needed for our argument using finite sums, without assuming any prior knowledge of the theory of confluence relations.
This allows us to dispense entirely with differentiation and integration.
In particular, we make no use of the iterated integral representation of multiple zeta values.

Second, we make several modifications to Hirose's algebraic construction while retaining its underlying ideas.
In particular, we use only one auxiliary letter $z$ throughout the proof, whereas Hirose uses a family of auxiliary letters.

Since multiple zeta values are defined by infinite series, some simple error estimates as $N\to\infty$ are unavoidable.
Apart from these estimates, the entire proof consists of elementary algebraic calculations.
\section{Preliminaries and outline of the proof}
\subsection{What we need from the theory of multiple zeta values}
The only prerequisites from the theory of multiple zeta values are the convergence of the defining series for admissible indices, certain explicit families of relations among multiple zeta values, and an algebraic framework often referred to as the Hoffman algebra.
In the next subsection, we introduce only as much of this algebraic framework as we need.
To keep this exposition self-contained, we give proofs of the following elementary lemma and of the convergence of multiple zeta values in \cref{appendix:convergence}.
\begin{lemma}\label{lem:harmonic}
For a positive integer $N$, put $H_{N-1}\coloneqq\sum_{0<n<N}1/n$.
Then for every positive integer $k$, we have
\[
\lim_{N\to\infty}\frac{(H_{N-1})^k}{N}=0.
\]
\end{lemma}
This elementary estimate is the only analytic tool we shall need.

As for explicit families of relations among multiple zeta values, we use the following well-known \emph{duality}.
In the notation of the next subsection, the \emph{dual index} $\bk^{\dagger}$ of an admissible index $\bk$ is defined by $\sfw(\bk^{\dagger})=\tau(\sfw(\bk))$.
\begin{proposition}\label{prop:duality}
For every admissible index $\bk$, we have $\zeta(\bk)=\zeta(\bk^{\dagger})$.
\end{proposition}
In keeping with the aim of this exposition, \cref{prop:duality}, like \cref{lem:harmonic}, should be proved without using integrals.
Such a proof was indeed given by Seki and Yamamoto \cite{SekiYamamoto2019}.
Although they treated a more general case, we present their argument specialized to duality in \cref{appendix:duality}.
In addition to duality, we need \cref{prop:confluence}, which corresponds to the confluence relations and for which we give an elementary proof in \cref{sec:confluence}.
Many other named families of relations among multiple zeta values are known, but no prior knowledge of any of them is required to follow our proof.
\subsection{Algebraic setup}
Let $\{x,y,z\}$ be our alphabet and denote the empty word by $1$.
We denote the length of a word $w$ by $\lvert w\rvert$.
The product of words is given by concatenation, and for sets $A$, $B$ of words, we put $AB\coloneqq\{ww' : w\in A, w'\in B\}$.
In such products, we write $w$ for $\{w\}$.
We denote by $A^*$ the submonoid generated by $A$ (the Kleene closure of $A$).
In the theory of multiple zeta values, the symbol $*$ is often used to denote the harmonic product (also called the stuffle product), which we do not use in this exposition.
For a word $w$ and a letter $a\in\{x,y,z\}$, let $\#_a(w)$ denote the number of occurrences of $a$ in $w$.

Let $\calH\coloneqq\bbZ\langle x, y\rangle$ and $\calH_z\coloneqq\bbZ\langle x, y, z\rangle$ be the noncommutative polynomial rings over $\bbZ$ in two and three variables, respectively.
We define the subalgebras $\calH^0\subset\calH$ and $\calH_z^0\subset\calH_z$ by
\[
\calH^0\coloneqq\bbZ+y\calH x,\qquad \calH_z^0\coloneqq\bbZ+\bbZ z+\sum_{u\in\{y,z\}, \ v\in\{x,z\}}u\calH_z v.
\]
We denote the homogeneous components of degree $k$ of $\calH^0$ and $\calH_z^0$ by $\calH^0_k$ and $\calH_{z,k}^0$, respectively.
For a nonempty index $\bk=(k_1,\dots, k_r)$, we write $\sfw(\bk)\coloneqq yx^{k_1-1}\cdots yx^{k_r-1}\in y\{x,y\}^*$.
We also put $\sfw(\varnothing)\coloneqq 1$.
We have $\lvert\sfw(\bk)\rvert=\wt(\bk)$.
Let $\tau$ be the anti-automorphism of $\calH$ determined by $\tau(x)=y$ and $\tau(y)=x$.
If $w\in\calH^0$, then $\tau(w)\in\calH^0$.
Throughout this paper, congruences in $\calH$ and $\calH_z$ are understood coefficientwise.

We define the \emph{shuffle product} $\sh$ on $\calH_z$ to be the $\bbZ$-bilinear product determined recursively by
\[
1\sh w=w\sh 1=w,\qquad uw\sh vw'=u(w\sh vw')+v(uw\sh w')
\]
for $u,v\in\{x,y,z\}$ and $w,w'\in\{x,y,z\}^*$.

We define the indicator function $\mathbf{1}_{\bullet}$ to be $1$ if $\bullet$ is true and $0$ otherwise.
\begin{definition}[Algebraic differentiation]
For $t\in\{x,z\}$, let $\partial_t\colon\calH_z\to\calH_z$ be the $\bbZ$-linear map given on words $w=a_1\cdots a_k$ by
\[
\partial_t(w)\coloneqq\sum_{i=1}^k(\mathbf{1}_{\{a_i,a_{i+1}\}=\{y,t\}}-\mathbf{1}_{\{a_{i-1},a_i\}=\{y,t\}})a_1\cdots\widehat{a_i}\cdots a_k.
\]
Here, $a_0\coloneqq x$, $a_{k+1}\coloneqq y$, and the hat over $a_i$ indicates that this letter is omitted.
\end{definition}
If $a_{i-1}=a_{i+1}$, then the coefficient of the term obtained by deleting $a_i$ is zero.
Thus, no new occurrence of $xx$ or $yy$ arises from deletion.
Applying the same observation to the endpoints $a_0=x$ and $a_{k+1}=y$, we obtain $\partial_t(\calH_z^0)\subset\calH_z^0$.

We define the $\bbZ$-linear map $\Const\colon\calH_z\to\calH$ by discarding all terms containing $z$ and the $\bbZ$-linear map $\cdot \ \big|_{z\to y}\colon\calH_z\to\calH$ by replacing each occurrence of $z$ with $y$.

For a word $w=a_1\cdots a_k\in\{x,z\}^*$, we define the linear maps $\partial_w\colon\calH_z\to\calH_z$ and $\varphi_w\colon\calH_z\to\calH$~by
\[
\partial_w\coloneqq\partial_{a_1}\circ\cdots\circ\partial_{a_k},\qquad \varphi_w\coloneqq\Const\circ \, \partial_w,
\]
where $\partial_1$ is understood to be the identity map.
\begin{lemma}\label{lem:basic_for_linearmaps}
For $t\in\{x,z\}$, the following identities hold.
\begin{align}
\partial_x(w)&=\partial_z(w)=0 && \text{for } w\in\calH^0,\label{eq:partial-zero}\\
\varphi_{xw'}(w)&=0 && \text{for } w'\in\{x,z\}^*,\ w\in\calH_z^0,\label{eq:phi-zero}\\
\partial_t(w\sh w')&=\partial_t(w)\sh w'+w\sh\partial_t(w') && \text{for } w,w'\in\calH_z,\label{eq:Leibniz}\\
\Const(w\sh w')&=\Const(w)\sh\Const(w') && \text{for } w,w'\in\calH_z.\label{eq:Const}\\
\partial_z(w)=0&\implies w\big|_{z\to y}\in\calH_k^0 && \text{for } k\geq 0,\ w\in\calH_{z,k}^0.\label{eq:specialization}
\end{align}
\end{lemma}
\begin{proof}
\eqref{eq:partial-zero}\quad
It suffices to consider a word $w=a_1\cdots a_k\in y\{x,y\}^*x$.
The equality $\partial_z(w)=0$ is immediate from the definition.
To see that $\partial_x(w)=0$, consider any maximal block of identical letters in $w$, say $a_i=a_{i+1}=\cdots=a_j$ with $a_{i-1}\neq a_i$ and $a_j\neq a_{j+1}$.
Deleting any one of these letters yields the same word.
Since $\mathbf{1}_{\{a_l,a_{l+1}\}=\{y,x\}}=\mathbf{1}_{a_l\neq a_{l+1}}$, the sum of the corresponding coefficients is
\[
\sum_{l=i}^j(\mathbf{1}_{a_l\neq a_{l+1}}-\mathbf{1}_{a_{l-1}\neq a_l})=\mathbf{1}_{a_j\neq a_{j+1}}-\mathbf{1}_{a_{i-1}\neq a_i}=1-1=0.
\]

\noindent
\eqref{eq:phi-zero}\quad
Since $\partial_x$ never deletes the letter $z$, we have $\Const\circ\,\partial_x=\partial_x\circ\Const$.
Moreover, $\partial_t(\calH_z^0)\subset\calH_z^0$ implies $\varphi_{w'}(w)\in\calH^0$.
Hence, by \eqref{eq:partial-zero}, we obtain
\[
\varphi_{xw'}(w)=(\Const\circ\,\partial_x\circ\,\partial_{w'})(w)=\partial_x(\varphi_{w'}(w))=0.
\]

\noindent
\eqref{eq:Leibniz}\quad
This identity was proved by Hirose and Sato \cite[Theorem~3]{HiroseSato2020}.
We give a different proof in \cref{appendix:Leibniz}.

\smallskip
\noindent
\eqref{eq:Const}\quad
By bilinearity, it suffices to consider words $w,w'$.
Every word occurring in $w\sh w'$ contains exactly as many occurrences of $z$ as $w$ and $w'$ combined.
This is immediate from the usual combinatorial interpretation of the shuffle product and also follows directly from its recursive definition by induction on $\lvert w\rvert+\lvert w'\rvert$.
Hence the assertion follows.

\smallskip
\noindent
\eqref{eq:specialization}\quad
The assertion is clear for $k=0$.
Suppose that $k\geq 1$ and write $w=w_1x+w_2z$ with $w_1,w_2\in\calH_z$.
For a word $w'=a_1\cdots a_k\in\calH_{z,k}^0$, grouping the terms corresponding to the same pair of adjacent letters and using $a_0=x$ and $a_{k+1}=y$, we obtain
\[
\partial_z(w')=\sum_{i=1}^{k-1}\mathbf{1}_{\{a_i,a_{i+1}\}=\{y,z\}}a_1\cdots a_{i-1}(a_{i+1}-a_i)a_{i+2}\cdots a_k+\mathbf{1}_{a_k=z}a_1\cdots a_{k-1}.
\]
Since $(a_{i+1}-a_i)\big|_{z\to y}=0$ whenever $\{a_i,a_{i+1}\}=\{y,z\}$, we have $\partial_z(w')\big|_{z\to y}=\mathbf{1}_{a_k=z}(a_1\cdots a_{k-1})\big|_{z\to y}$.
Hence, $\partial_z(w)\big|_{z\to y}=w_2\big|_{z\to y}$.
Thus, if $\partial_z(w)=0$, we obtain $w\big|_{z\to y}=w_1\big|_{z\to y}x\in\calH_k^0$.
\end{proof}
\subsection{Outline of the proof}
We write $[r]\coloneqq\{1,\dots, r\}$ and, for an index $\bk=(k_1,\dots, k_r)$, set $o(\bk)\coloneqq\#\{i\in[r] : k_i\equiv 1 \pmod{2}\}$.
We denote the set of indices of weight $k$ all of whose components are at least $2$ by $\bbI_k^{\geq 2}\coloneqq\{\bk=(k_1,\dots, k_r)\in\bbI_k : k_1,\dots, k_r\geq 2\}$.
Our main task is to prove the following proposition.
\begin{proposition}[Dropping ones modulo two]\label{prop:main}
For every $k\geq 0$ and every $\bk\in\bbI_k$, we have
\[
\zeta(\bk)\in\sum_{\bl\in\bbI^{\geq 2}_k, \ 2\dep(\bl)\geq k-o(\bk)}\bbZ\zeta(\bl)+2\calZ_k.
\]
\end{proposition}
We first explain how to deduce \cref{thm:Hirose} from \cref{prop:main}.
\begin{corollary}\label{cor}
For every $k\geq 0$, we have $\calZ_k=\calZ_k^{\rH}+2\calZ_k$.
\end{corollary}
\begin{proof}
Let $\bk\in\bbI_k$.
For each index $\bl=(l_1,\dots, l_s)\in\bbI^{\geq 2}_k$ satisfying $2s\geq k-o(\bk)$, we have
\[
o(\bl)\leq\sum_{i=1}^s(l_i-2)=k-2s\leq o(\bk).
\]
If $l_i\geq 4$ for some $i$, then the first inequality is strict, so that $o(\bl)<o(\bk)$.
Thus, by \cref{prop:main} and induction on $o(\bk)$, we obtain $\calZ_k\subset\calZ_k^{\rH}+2\calZ_k$.
The reverse inclusion is obvious.
\end{proof}
\begin{proof}[Proof that \cref{cor} implies \cref{thm:Hirose}]
Fix $k\geq 2$ and let $\bv$ and $\bh$ be the column vectors obtained by listing the values $\zeta(\bk)$ for $\bk\in\bbI_k$ and $\bk\in\bbI_k^{\rH}$, respectively.
By \cref{cor}, there exist a $2^{k-2}\times d_k$ matrix $A$ and a square matrix $B$ of order $2^{k-2}$, both with integer entries, such that $\bv=A\bh+2B\bv$.
Hence, we have
\[
\bv=\frac{\mathrm{adj}(I-2B)A}{\det(I-2B)}\bh,
\]
where $I$ is the identity matrix of order $2^{k-2}$ and $\mathrm{adj}(I-2B)$ is the adjugate of $I-2B$.
Since $I-2B$ has integer entries and $\det(I-2B)\equiv 1\pmod{2}$, we obtain \cref{thm:Hirose}.
\end{proof}
For $k\geq 0$, set $W_k\coloneqq\Span_{\bbZ}\{w\in\{y,z\}\{x,y,z\}^*x\{z\}^* : \lvert w\rvert=k\}\subset\calH_{z,k}^0$.
\begin{proposition}[Confluence relations via finite sums]\label{prop:confluence}
Let $k\geq 0$ and let $w\in W_k$ satisfy $\partial_z(w)=0$ and $\varphi_{w'}(w)=0$ for every $w'\in\{1\}\cup z\{x,z\}^*$.
By \cref{lem:basic_for_linearmaps} \eqref{eq:specialization}, we may write
\[
w\big|_{z\to y}=\sum_{\bl\in\bbI_k}a_{\bl}\sfw(\bl).
\]
Then we have
\[
\sum_{\bl\in\bbI_k}(-1)^{\dep(\bl)}a_{\bl}\zeta(\bl)=0.
\]
\end{proposition}
This proposition is essentially a reformulation of the confluence relations
of Hirose and Sato \cite{HiroseSato2019}.
In \cref{sec:confluence}, we give a proof using finite sums.

For $k, q\geq 0$, put $W_{k,q}\coloneqq\Span_{\bbZ}\{w\in\{y,z,yx,zx\}^*\{yx,zx\}\{z\}^* : \lvert w\rvert=k,\ \#_x(w)\geq q\}\subset W_k$.
\begin{proposition}\label{prop:construction}
Let $k\geq 2$.
Then for every $w\in z\{x,z\}^{k-2}x$, there exists $w^{\sharp}\in W_{k,q(w)}$ such that
$\partial_z(w^{\sharp})=0$ and $\varphi_{w'}(w^{\sharp})\equiv \mathbf{1}_{w'=w}\pmod{2}$ for every $w'\in\{x,z\}^*$.
Here, writing $w\big|_{z\to y}=\sfw(\bk)$, we put $q(w)\coloneqq(k-o(\bk))/2$.
\end{proposition}
We construct $w^{\sharp}$ in \cref{sec:construction}.
For $w$ satisfying $w\big|_{z\to y}=\sfw(\bk)$, a slight modification of $w^{\sharp}$ yields an element $w^{\flat}$ satisfying the assumptions of \cref{prop:confluence}, thereby giving rise to a relation among multiple zeta values.
Modulo $2\calZ_k$, this relation expresses $\zeta(\bk)$ as a linear combination of multiple zeta values arising from $w^{\sharp}$.
Applying duality to each term on the right-hand side yields the desired result on dropping ones.
\begin{proof}[Proof that \cref{prop:confluence,prop:construction} imply \cref{prop:main}]
Let $k\geq 2$ and take $\bk=(k_1,\dots, k_r)\in\bbI_k$.
Set $w\coloneqq zx^{k_1-1}\cdots zx^{k_r-1}$ and take $w^{\sharp}\in W_{k,\frac{k-o(\bk)}{2}}$ as in \cref{prop:construction}.
Put
\[
w^{\flat}\coloneqq w^{\sharp}-\sum_{w'\in\{x,z\}^*}\varphi_{w'}(w^{\sharp})\sh w'.
\]
Since $w^\sharp$ is homogeneous of degree $k$, we have $\varphi_{w'}(w^{\sharp})=0$ whenever $\lvert w'\rvert>k$, so that the sum is effectively finite.
Let us verify that $w^{\flat}$ satisfies the assumptions of \cref{prop:confluence}.

For $w'\in\{x,z\}^*$, we have $\varphi_{xw'}(w^{\sharp})=0$ by \cref{lem:basic_for_linearmaps} \eqref{eq:phi-zero}.
Moreover, since $\partial_z(w^{\sharp})=0$, we have $\varphi_{w'z}(w^{\sharp})=\varphi_{w'}(\partial_z(w^{\sharp}))=0$.
Hence
\[
w^{\flat}=w^{\sharp}-\sum_{w'\in\{1\}\cup z\{x,z\}^*x}\varphi_{w'}(w^{\sharp})\sh w'.
\]
Since $\partial_t(\calH_z^0)\subset\calH_z^0$ and $\Const(\calH_z^0)=\calH^0$, we have $\varphi_{w'}(w^{\sharp})=\Const(\partial_{w'}(w^{\sharp}))\in\calH^0$.
Thus, for $w'\in\{1\}\cup z\{x,z\}^*x$, every word occurring in $\varphi_{w'}(w^{\sharp})\sh w'$ begins with $y$ or $z$ and ends with $x$.
Moreover, its length is $(k-\lvert w'\rvert)+\lvert w'\rvert=k$.
It follows that $\varphi_{w'}(w^{\sharp})\sh w'\in W_k$.
Together with $w^{\sharp}\in W_k$, this implies $w^{\flat}\in W_k$.

Since $\varphi_{w'}(w^{\sharp})\in\calH^0$, we have $\partial_z(\varphi_{w'}(w^{\sharp}))=0$ by \cref{lem:basic_for_linearmaps} \eqref{eq:partial-zero}.
Moreover, by definition, $\partial_z(w')=0$ for $w'\in\{1\}\cup \{x,z\}^*x$.
Hence, by \cref{lem:basic_for_linearmaps} \eqref{eq:Leibniz}, we obtain
\[
\partial_z(\varphi_{w'}(w^{\sharp})\sh w')=\partial_z(\varphi_{w'}(w^{\sharp}))\sh w'+\varphi_{w'}(w^{\sharp})\sh\partial_z(w')=0.
\]
Together with $\partial_z(w^{\sharp})=0$, this implies $\partial_z(w^{\flat})=0$.

Let $w'\in\{1\}\cup z\{x,z\}^*$, $w''\in\{x,z\}^*$ and $\alpha\in\calH^0$.
Since $\alpha\in\calH^0$, it follows from \cref{lem:basic_for_linearmaps} \eqref{eq:Leibniz} and \eqref{eq:partial-zero} that $\partial_t(\alpha\sh w')=\partial_t(\alpha)\sh w'+\alpha\sh\partial_t(w')=\alpha\sh\partial_t(w')$ for $t\in\{x,z\}$.
Iterating this identity, we obtain $\partial_{w''}(\alpha\sh w')=\alpha\sh\partial_{w''}(w')$.
Hence, by \cref{lem:basic_for_linearmaps} \eqref{eq:Const}, we obtain
\[
\varphi_{w''}(\alpha\sh w')=\Const(\alpha\sh\partial_{w''}(w'))=\alpha\sh\varphi_{w''}(w').
\]
On the other hand, since $w'$ contains no $y$, we have $\partial_{w''}(w')=\beta$ if $w'=\beta w''$ for some word $\beta$, and $\partial_{w''}(w')=0$ otherwise.
Since $\beta$ necessarily contains $z$ unless it is the empty word, we obtain $\varphi_{w''}(w')=\mathbf{1}_{w'=w''}$.
Consequently, $\varphi_{w''}(\alpha\sh w')=\alpha\sh\mathbf{1}_{w'=w''}=\mathbf{1}_{w'=w''}\alpha$.
Hence
\[
\varphi_{w''}(w^{\flat})=\varphi_{w''}(w^{\sharp})-\sum_{w'\in\{1\}\cup z\{x,z\}^*}\mathbf{1}_{w'=w''}\varphi_{w'}(w^{\sharp})=0.
\]

We have thus shown that $w^{\flat}$ satisfies the assumptions of \cref{prop:confluence}.
By \cref{lem:basic_for_linearmaps} \eqref{eq:specialization}, we have $w^{\flat}\big|_{z\to y}, w^{\sharp}\big|_{z\to y}\in\calH_k^0$, so that we may write
\[
w^{\flat}\big|_{z\to y}=\sum_{\bl\in\bbI_k}a_{\bl}\sfw(\bl),\qquad w^{\sharp}\big|_{z\to y}=\sum_{\bl\in\bbI_k}b_{\bl}\sfw(\bl)
\]
with $a_{\bl}, b_{\bl}\in\bbZ$.
It follows from $\varphi_{w'}(w^{\sharp})\equiv \mathbf{1}_{w'=w}\pmod{2}$ that $w^{\flat}\equiv w^{\sharp}-w\pmod{2}$.
Hence $w^{\flat}\big|_{z\to y}\equiv w^{\sharp}\big|_{z\to y}-\sfw(\bk)\pmod{2}$.
Comparing coefficients, we obtain $a_{\bl}\equiv b_{\bl}-\mathbf{1}_{\bl=\bk}\pmod{2}$ for every $\bl\in\bbI_k$.
By \cref{prop:confluence}, we have
\[
\sum_{\bl\in\bbI_k}(-1)^{\dep(\bl)}a_{\bl}\zeta(\bl)=0.
\]
Since we may drop the signs modulo $2\calZ_k$, we obtain
\[
0\equiv\sum_{\bl\in\bbI_k}a_{\bl}\zeta(\bl)\equiv\sum_{\bl\in\bbI_k}b_{\bl}\zeta(\bl)-\zeta(\bk)\pmod{2\calZ_k},
\]
that is,
\[
\zeta(\bk)\equiv\sum_{\bl\in\bbI_k}b_{\bl}\zeta(\bl)=\sum_{\bl\in\bbI_k}b_{\bl}\zeta(\bl^{\dagger})\pmod{2\calZ_k},
\]
where the last equality follows from duality (\cref{prop:duality}).
Since $w^{\sharp}\in W_{k,\frac{k-o(\bk)}{2}}$, every word occurring in $w^{\sharp}$ contains no $xx$ and at least $\frac{k-o(\bk)}{2}$ occurrences of $x$.
The same holds for every word occurring in $w^{\sharp}\big|_{z\to y}$.
Thus, if $b_{\bl}\neq0$, then $\sfw(\bl)$ contains no $xx$ and satisfies $\#_x(\sfw(\bl))\geq\frac{k-o(\bk)}{2}$.
Now, $\sfw(\bl)$ contains no $xx$ if and only if $\tau(\sfw(\bl))=\sfw(\bl^{\dagger})$ contains no $yy$, which in turn is equivalent to $\bl^{\dagger}\in\bbI_k^{\geq 2}$.
Moreover, $\dep(\bl^{\dagger})=\#_y(\sfw(\bl^{\dagger}))=\#_x(\sfw(\bl))\geq\frac{k-o(\bk)}{2}$.
This proves \cref{prop:main}.
\end{proof}
\section{Proof of \cref{prop:confluence}}\label{sec:confluence}
Let $N\geq 2$ be an integer.
For an integer $m$ with $0\leq m<N$ and a word $w=c_1x^{k_1-1}\cdots c_rx^{k_r-1}\in\{y,z\}\{x,y,z\}^*$, where $k_i$ is a positive integer and $c_i\in\{y,z\}$ for each $i\in[r]$, we define the finite sum $\xi_{m,N}(w)$ by
\[
\xi_{m,N}(w)\coloneqq(-1)^r\sum_{\substack{0<n_1<\cdots<n_r<N \\ D^w_{n_1,\dots, n_r}=m}}\frac{1}{n_1^{k_1}\cdots n_r^{k_r}}.
\]
Here, setting $n_0\coloneqq0$, $n_{r+1}\coloneqq N$, $c_{r+1}\coloneqq y$, and $\Delta^w_i\coloneqq\mathbf{1}_{c_i=z}-\mathbf{1}_{c_{i+1}=z}$, we have
\[
0\leq D^w_{n_1,\dots, n_r}\coloneqq\sum_{i\in[r], c_i=z}(n_i-n_{i-1})=\sum_{i\in[r]}\mathbf{1}_{c_i=z}(n_i-n_{i-1})=\sum_{i\in[r]}\Delta^w_i n_i\leq n_r<N.
\]
We put $\xi_{m,N}(1)\coloneqq\mathbf{1}_{m=0}$ and extend $\xi_{m,N}$ by linearity to obtain a map $\xi_{m,N}\colon\bbZ+y\calH_z+z\calH_z\to\bbQ$.
Since $n_i-n_{i-1}>0$, we have $\xi_{0,N}(w)=\xi_{0,N}(\Const(w))$.

For $1\leq m<N$ and $w\in\calH^0_z$, we define the error term $E_{m,N}(w)$ by
\[
m\xi_{m,N}(w)=\xi_{m,N}(\partial_x(w))-\sum_{j=0}^{m-1}\xi_{j,N}(\partial_z(w))+E_{m,N}(w).
\]
\begin{lemma}\label{lem:error-explicit}
Let $1\leq m<N$ and $k\geq 2$, and let $w=c_1x^{k_1-1}\cdots c_rx^{k_r-1}\in\calH_{z,k}^0$ be a word.
If $w$ ends in $x$, i.e., $k_r\geq 2$, then $E_{m,N}(w)=0$.
If $w$ ends in $z$, i.e., $k_r=1$, then
\[
E_{m,N}(w)=(-1)^{r-1}\sum_{\substack{0<n_1<\cdots<n_{r-1}<N \\ N-m\leq\sum_{i\in[r-1], c_i=y}(n_i-n_{i-1})}}\frac{1}{n_1^{k_1}\cdots n_{r-1}^{k_{r-1}}}.
\]
\end{lemma}
\begin{proof}
For each $i\in[r]$, write $w=\alpha_i c_ix^{k_i-1}\beta_i$, where
\[
\alpha_i\coloneqq c_1x^{k_1-1}\cdots c_{i-1}x^{k_{i-1}-1},\qquad \beta_i\coloneqq c_{i+1}x^{k_{i+1}-1}\cdots c_rx^{k_r-1}.
\]
In particular, $\alpha_1=\beta_r=1$.
\begin{claim}
The following identities hold.
\begin{align}
\partial_x(w)&=\sum_{i\in[r], \ k_i\geq 2}\Delta_i^w\alpha_i c_ix^{k_i-2}\beta_i+\sum_{i\in[r-1], \ k_i=1}\Delta_i^w\alpha_i zx^{k_{i+1}-1}\beta_{i+1},\label{eq:partial-x-explicit}\\
\partial_z(w)&=\sum_{i\in[r-1], \ k_i=1}\Delta_i^w\alpha_i(y-z)x^{k_{i+1}-1}\beta_{i+1}+\mathbf{1}_{k_r=1}\alpha_r.\label{eq:partial-z-explicit}
\end{align}
\end{claim}
\begin{proof}[Proof of the claim \eqref{eq:partial-x-explicit}]
\renewcommand{\qedsymbol}{$\blacksquare$}
We first consider the terms obtained by deleting an $x$.
For each $i\in[r]$ with $k_i\geq 2$, deleting any one of the $k_i-1$ consecutive $x$'s immediately following $c_i$ yields the same word $\alpha_i c_ix^{k_i-2}\beta_i$.
The sum of the corresponding coefficients is
\[
\mathbf{1}_{c_{i+1}=y}-\mathbf{1}_{c_i=y}
=(1-\mathbf{1}_{c_{i+1}=z})-(1-\mathbf{1}_{c_i=z})
=\Delta_i^w.
\]
This gives the first sum on the right-hand side of \eqref{eq:partial-x-explicit}.

We next consider the terms obtained by deleting a $y$.
For each maximal block of consecutive $y$'s in $w$, let $u$ and $v$ be the letters immediately preceding and following the block, respectively, taking the left endpoint $x$ into account.
Since $w$ does not end in $y$, we have $u,v\in\{x,z\}$.
Deleting any one of the $y$'s in the block yields the same word, and the sum of the corresponding coefficients is
\[
\mathbf{1}_{v=x}-\mathbf{1}_{u=x}=(1-\mathbf{1}_{v=z})-(1-\mathbf{1}_{u=z})=\mathbf{1}_{u=z}-\mathbf{1}_{v=z}.
\]
We may therefore delete the first $y$ in the block with coefficient $+1$ if $u=z$ and the last $y$ with coefficient $-1$ if $v=z$.
Thus, the total contribution from deleting a $y$ can be computed by making the replacements $zy\mapsto z$, $yz\mapsto -z$ one occurrence at a time and summing the resulting terms.
For each $i\in[r-1]$ with $k_i=1$, the contribution from the adjacent pair $c_ic_{i+1}$ is therefore $\Delta_i^w\alpha_i zx^{k_{i+1}-1}\beta_{i+1}$.
This gives the second sum on the right-hand side of \eqref{eq:partial-x-explicit}.
\end{proof}
\begin{proof}[Proof of the claim \eqref{eq:partial-z-explicit}]
\renewcommand{\qedsymbol}{$\blacksquare$}
By the definition of $\partial_z$, the contributions from adjacent pairs of letters in $w$ are given by $zy\mapsto y-z$, $yz\mapsto z-y$.
Hence, for each $i\in[r-1]$ with $k_i=1$, the contribution from the adjacent pair $c_ic_{i+1}$ is $\Delta_i^w\alpha_i(y-z)x^{k_{i+1}-1}\beta_{i+1}$.
Moreover, if $k_r=1$, then $c_r=z$, and the pair consisting of the last letter $z$ and the right endpoint $y$ contributes $\alpha_r$.
This proves \eqref{eq:partial-z-explicit}.
\end{proof}
Since $m=D^w_{n_1,\dots,n_r}=\sum_{i\in[r]}\Delta_i^w n_i$ in the sum defining $\xi_{m,N}(w)$, we have
\begin{align*}
m\xi_{m,N}(w)&=(-1)^r\sum_{i\in[r]}\Delta_i^w
\sum_{\substack{0<n_1<\cdots<n_r<N\\D^w_{n_1,\dots,n_r}=m}}
\frac{1}{n_1^{k_1}\cdots n_i^{k_i-1}\cdots n_r^{k_r}}\\
&=\sum_{i\in[r], \ k_i\geq 2}\Delta_i^w\xi_{m,N}(\alpha_i c_ix^{k_i-2}\beta_i)+(-1)^r\sum_{i\in[r], \ k_i=1}\Delta_i^w\sum_{\substack{0<n_1<\cdots<n_r<N\\D^w_{n_1,\dots,n_r}=m}}\frac{1}{n_1^{k_1}\cdots \widehat{n_i^{k_i}}\cdots n_r^{k_r}},
\end{align*}
where the last equality follows from $D^{\alpha_i c_ix^{k_i-2}\beta_i}_{n_1,\dots,n_r}=D^w_{n_1,\dots,n_r}$ for $k_i\geq 2$.
Substituting this identity together with \eqref{eq:partial-x-explicit} and \eqref{eq:partial-z-explicit} into the definition of $E_{m,N}(w)$, we obtain
\begin{equation}\label{eq:error-decomposition}
\begin{aligned}
E_{m,N}(w)&=(-1)^r\sum_{i\in[r], \ k_i=1}\Delta_i^w\sum_{\substack{0<n_1<\cdots<n_r<N\\D^w_{n_1,\dots,n_r}=m}}\frac{1}{n_1^{k_1}\cdots \widehat{n_i^{k_i}}\cdots n_r^{k_r}}\\
&\quad+\sum_{\substack{i\in[r-1] \\ k_i=1}}\Delta_i^w\sum_{j=0}^{m-1}\xi_{j,N}(\alpha_i yx^{k_{i+1}-1}\beta_{i+1})-\sum_{\substack{i\in[r-1] \\ k_i=1}}\Delta_i^w\sum_{j=0}^{m}\xi_{j,N}(\alpha_i zx^{k_{i+1}-1}\beta_{i+1})\\
&\quad+\mathbf{1}_{k_r=1}\sum_{j=0}^{m-1}\xi_{j,N}(\alpha_r).
\end{aligned}
\end{equation}

We show that, for each $i\in[r-1]$ with $k_i=1$, the contributions from the first three terms on the right-hand side of \eqref{eq:error-decomposition} cancel.
We may assume that $\Delta_i^w\neq 0$, so that $c_ic_{i+1}\in\{zy,yz\}$.
Fix $0<n_1<\cdots<n_{i-1}<n_{i+1}<\cdots<n_r<N$ and put $q\coloneqq\sum_{j\in[r]\setminus\{i,i+1\}, c_j=z}(n_j-n_{j-1})$.
Then
\[
D^w_{n_1,\dots,n_r}
=\begin{cases}
q+n_i-n_{i-1}&\text{if }c_ic_{i+1}=zy,\\
q+n_{i+1}-n_i&\text{if }c_ic_{i+1}=yz.
\end{cases}
\]
In either case, as $n_i$ ranges over the integers satisfying $n_{i-1}<n_i<n_{i+1}$, the quantity $D^w_{n_1,\dots,n_r}$ takes each of the values $q+1,\dots,q+n_{i+1}-n_{i-1}-1$ exactly once.
Hence
\[
\sum_{\substack{n_{i-1}<n_i<n_{i+1}\\D^w_{n_1,\dots,n_r}=m}}1=\mathbf{1}_{q<m<q+n_{i+1}-n_{i-1}}.
\]
On the other hand, replacing $c_ic_{i+1}$ by a single letter merges the two differences $n_i-n_{i-1}$ and $n_{i+1}-n_i$ into $n_{i+1}-n_{i-1}$.
Thus,
\[
D^{\alpha_i yx^{k_{i+1}-1}\beta_{i+1}}_{n_1,\dots,\widehat{n_i},\dots,n_r}=q,\qquad D^{\alpha_i zx^{k_{i+1}-1}\beta_{i+1}}_{n_1,\dots,\widehat{n_i},\dots,n_r}=q+n_{i+1}-n_{i-1}.
\]
Therefore, the sum of the corresponding contributions from the first three terms on the right-hand side of \eqref{eq:error-decomposition} is
\begin{align*}
&\frac{(-1)^{r-1}\Delta_i^w}{n_1^{k_1}\cdots \widehat{n_i^{k_i}}\cdots n_r^{k_r}}
\left(-\mathbf{1}_{q<m<q+n_{i+1}-n_{i-1}}+\sum_{j=0}^{m-1}\mathbf{1}_{q=j}-\sum_{j=0}^{m}\mathbf{1}_{q+n_{i+1}-n_{i-1}=j}\right)\\
&=\frac{(-1)^{r-1}\Delta_i^w}{n_1^{k_1}\cdots \widehat{n_i^{k_i}}\cdots n_r^{k_r}}\left(-\mathbf{1}_{q<m<q+n_
{i+1}-n_{i-1}}+\mathbf{1}_{q<m}-\mathbf{1}_{q+n_{i+1}-n_{i-1}\leq m}\right)=0.
\end{align*}

If $k_r\geq 2$, this proves that $E_{m,N}(w)=0$.
Suppose now that $k_r=1$.
Since $c_r=z$ and $c_{r+1}=y$, we have $\Delta_r^w=1$.
Thus, only the contribution from $i=r$ in the first term and the last term on the right-hand side of \eqref{eq:error-decomposition} remain, giving
\[
E_{m,N}(w)=(-1)^r
\sum_{\substack{0<n_1<\cdots<n_r<N\\D^w_{n_1,\dots,n_r}=m}}
\frac{1}{n_1^{k_1}\cdots n_{r-1}^{k_{r-1}}}
+\sum_{j=0}^{m-1}\xi_{j,N}(\alpha_r).
\]
For each $0<n_1<\cdots<n_{r-1}<N$, put $q\coloneqq D^{\alpha_r}_{n_1,\dots,n_{r-1}}$.
Since $D^w_{n_1,\dots,n_r}=q+n_r-n_{r-1}$, we have
\[
\sum_{\substack{n_{r-1}<n_r<N\\D^w_{n_1,\dots,n_r}=m}}1=\mathbf{1}_{q<m<q+N-n_{r-1}}.
\]
It follows that
\[
(-1)^{r-1}E_{m,N}(w)=\sum_{0<n_1<\cdots<n_{r-1}<N}\frac{\mathbf{1}_{q<m}-\mathbf{1}_{q<m<q+N-n_{r-1}}}{n_1^{k_1}\cdots n_{r-1}^{k_{r-1}}}=\sum_{\substack{0<n_1<\cdots<n_{r-1}<N\\q+N-n_{r-1}\leq m}}\frac{1}{n_1^{k_1}\cdots n_{r-1}^{k_{r-1}}}.
\]
Finally, the assertion follows from
\[
n_{r-1}-q=\sum_{i\in[r-1]}(n_i-n_{i-1})-\sum_{i\in[r-1], \ c_i=z}(n_i-n_{i-1})=\sum_{i\in[r-1], \ c_i=y}(n_i-n_{i-1}).
\qedhere
\]
\end{proof}

\begin{corollary}\label{cor:error-estimate}
For $1\leq m<N$, $k\geq 2$, and $w\in\calH_{z,k}^0$, we have
\[
E_{m,N}(w)\ll_w\frac{m(H_{N-1})^{k-2}}{N-m}.
\]
Here, the notation $\ll_w$ means that the absolute value of the left-hand side is bounded above by the right-hand side multiplied by a constant depending only on $w$.
Moreover, if $w\in W_k$, then
\[
E_{m,N}(w)\ll_w\frac{(H_{N-1})^{k-1}}{N-m}.
\]
\end{corollary}
\begin{proof}
By linearity, it suffices to consider a word $w=c_1x^{k_1-1}\cdots c_rx^{k_r-1}$.
By \cref{lem:error-explicit}, we may assume that $k_r=1$, in which case $r\geq 2$.
Since
\[
N-m\leq\sum_{i\in[r-1], \ c_i=y}(n_i-n_{i-1})\leq n_{r-1}
\]
in the sum in \cref{lem:error-explicit}, we have
\[
\lvert E_{m,N}(w)\rvert\leq (H_{N-1})^{r-2}\sum_{N-m\leq n_{r-1}<N}\frac{1}{n_{r-1}}\leq\frac{m(H_{N-1})^{r-2}}{N-m}\leq\frac{m(H_{N-1})^{k-2}}{N-m}.
\]

Suppose now that $w\in W_k$.
Since $w$ contains at least one $x$, we may put $s\coloneqq\max\{i\in[r] : k_i\geq 2\}$.
By the definition of $W_k$, all letters following the last occurrence of $x$ in $w$ are $z$'s.
Hence $c_i=z$ for all $i>s$, so that
\[
N-m\leq\sum_{i\in[r-1], \ c_i=y}(n_i-n_{i-1})\leq\sum_{i=1}^s(n_i-n_{i-1})=n_s.
\]
Since $k_s\geq 2$, we have
\[
\frac{1}{n_s^{k_s}}\leq\frac{1}{N-m}\cdot\frac{1}{n_s^{k_s-1}}\leq\frac{1}{N-m}\cdot\frac{1}{n_s}.
\]
Thus,
\[
\lvert E_{m,N}(w)\rvert\leq\frac{1}{N-m}\sum_{0<n_1<\cdots<n_{r-1}<N}\frac{1}{n_1\cdots n_{r-1}}\leq\frac{(H_{N-1})^{r-1}}{N-m}\leq\frac{(H_{N-1})^{k-1}}{N-m}.
\qedhere
\]
\end{proof}
\begin{lemma}\label{lem:xi-estimate}
Let $k\geq 0$ and let $w\in\calH_{z,k}^0$ satisfy $\varphi_{w'}(w)=0$ for every $w'\in\{1\}\cup z\{x,z\}^*$.
Then $\xi_{0,N}(w)=0$ and, for $1\leq m<N$, we have
\[
\xi_{m,N}(w)\ll_w\frac{(H_{N-1})^{k-1}}{N-m}.
\]
\end{lemma}
\begin{proof}
By \cref{lem:basic_for_linearmaps} \eqref{eq:phi-zero}, we have $\varphi_{w'}(w)=0$ for every $w'\in\{x,z\}^*$.
In particular, since $\Const(w)=\varphi_1(w)=0$, we have $\xi_{0,N}(w)=\xi_{0,N}(\Const(w))=0$.

We prove the estimate by induction on $k$.
For $k=0,1$, we have $w=0$ by the assumptions $\varphi_1(w)=0$ and $\varphi_z(w)=0$, respectively, since $\calH_{z,0}^0=\bbZ$, $\calH_{z,1}^0=\bbZ z$, and $\varphi_1(1)=\varphi_z(z)=1$.
Suppose that $k\geq 2$.
For each $t\in\{x,z\}$, we have $\partial_t(w)\in\calH_{z,k-1}^0$ and
\[
\varphi_{w'}(\partial_t(w))=\varphi_{w't}(w)=0\qquad\text{for }w'\in\{x,z\}^*.
\]
Thus, the induction hypothesis applies to $\partial_t(w)$.
In particular, $\xi_{0,N}(\partial_z(w))=0$.

By the definition of $E_{m,N}(w)$, the induction hypothesis, and the first estimate in \cref{cor:error-estimate}, we obtain
\begin{align*}
m\lvert\xi_{m,N}(w)\rvert&\leq\lvert\xi_{m,N}(\partial_x(w))\rvert+\sum_{j=1}^{m-1}\lvert\xi_{j,N}(\partial_z(w))\rvert+\lvert E_{m,N}(w)\rvert\\
&\ll_w\frac{(H_{N-1})^{k-2}}{N-m}+\sum_{j=1}^{m-1}\frac{(H_{N-1})^{k-2}}{N-j}+\frac{m(H_{N-1})^{k-2}}{N-m}\\
&\leq\frac{(H_{N-1})^{k-2}}{N-m}+(m-1)\frac{(H_{N-1})^{k-2}}{N-m}+\frac{m(H_{N-1})^{k-2}}{N-m}=\frac{2m(H_{N-1})^{k-2}}{N-m},
\end{align*}
where we have used $N-j\geq N-m$ for $j\leq m$.
Dividing by $m$ and using $H_{N-1}\geq 1$, we obtain the desired estimate.
\end{proof}
\begin{proof}[Proof of \cref{prop:confluence}]
For $k=0,1$, we have $w=0$ as in the proof of \cref{lem:xi-estimate}.
Suppose that $k\geq 2$.
By \cref{lem:xi-estimate}, we have $\xi_{0,N}(w)=0$.
Moreover, since $\partial_z(w)=0$, we have
\[
m\xi_{m,N}(w)=\xi_{m,N}(\partial_x(w))+E_{m,N}(w)\qquad\text{for }1\leq m<N.
\]
As in the proof of \cref{lem:xi-estimate}, we have $\partial_x(w)\in\calH_{z,k-1}^0$ and $\varphi_{w'}(\partial_x(w))=\varphi_{w'x}(w)=0$ for $w'\in\{x,z\}^*$.
Thus, applying \cref{lem:xi-estimate} to $\partial_x(w)$ and using the second estimate in \cref{cor:error-estimate} since $w\in W_k$, we obtain
\[
m\lvert\xi_{m,N}(w)\rvert\leq\lvert\xi_{m,N}(\partial_x(w))\rvert+\lvert E_{m,N}(w)\rvert\ll_w\frac{(H_{N-1})^{k-2}}{N-m}+\frac{(H_{N-1})^{k-1}}{N-m}
\ll_w\frac{(H_{N-1})^{k-1}}{N-m}.
\]
Consequently,
\begin{align*}
\left\lvert\sum_{m=0}^{N-1}\xi_{m,N}(w)\right\rvert&\leq\sum_{m=1}^{N-1}\lvert\xi_{m,N}(w)\rvert\ll_w(H_{N-1})^{k-1}\sum_{m=1}^{N-1}\frac{1}{m(N-m)}\\
&=\frac{(H_{N-1})^{k-1}}{N}\sum_{m=1}^{N-1}\left(\frac{1}{m}+\frac{1}{N-m}\right)=\frac{2(H_{N-1})^k}{N}\xrightarrow{N\to\infty}0
\end{align*}
by \cref{lem:harmonic}.

On the other hand, for each word $\alpha$ occurring in $w$, summing over $m$ removes the condition $D^\alpha_{n_1,\dots, n_r}=m$ in the definition of $\xi_{m,N}(\alpha)$, since $0\leq D^\alpha_{n_1,\dots, n_r}<N$.
The resulting sum depends only on $\alpha\big|_{z\to y}$.
Thus, by linearity, we have
\[
\sum_{m=0}^{N-1}\xi_{m,N}(w)=\sum_{\bl=(l_1,\dots,l_s)\in\bbI_k}(-1)^s a_{\bl}\sum_{0<n_1<\cdots<n_s<N}\frac{1}{n_1^{l_1}\cdots n_s^{l_s}}\xrightarrow{N\to\infty}\sum_{\bl\in\bbI_k}(-1)^{\dep(\bl)}a_{\bl}\zeta(\bl).
\]
Comparing the two limits completes the proof.
\end{proof}
\section{Proof of \cref{prop:construction}}\label{sec:construction}
We begin by recursively defining the elements $\Xi_{\beta}$ that serve as the building blocks of $w^{\sharp}$.
\begin{definition}\label{def:Xi}
Let $\beta\in z\{x,z\}^*$.
We extend the definition of $q$ in \cref{prop:construction} by putting
\[
q(\beta)\coloneqq\frac{\lvert\beta\rvert-o(\bk)}{2},
\]
where $\bk\in\bbI$ is determined by $\beta\big|_{z\to y}=\sfw(\bk)$.
We recursively define $\Xi_\beta\in\calH_z$ by
\[
\Xi_\beta\coloneqq
\begin{cases}
\beta & \text{if } \beta\in\{z,zx\}^*,\\
\gamma y(x\sh\Xi_{\beta'}) & \text{if } \beta=\beta'xx\gamma,
\end{cases}
\]
where $\beta'\in z\{x,z\}^*$ and $\gamma\in\{z,zx\}^*$.
\end{definition}

To see that $\Xi_\beta$ is well defined, we decompose $\beta$ into blocks $z$, $zx$, and $xx$ from right to left by successively removing the last letter if it is $z$ and the last two letters if the last letter is $x$.
If no block $xx$ occurs, then $\beta\in\{z,zx\}^*$.
Otherwise, the rightmost block $xx$ uniquely determines the decomposition $\beta=\beta'xx\gamma$ in \cref{def:Xi}.

Since each $zx^{k_i-1}$ contributes exactly one block $z$ if $k_i$ is odd and none otherwise, the number of blocks of length two is $q(\beta)$.
In particular, we have
\begin{equation}\label{eq:q-formula}
q(\beta'xx\gamma)=q(\beta')+1+\#_x(\gamma).
\end{equation}
\begin{definition}
For $\gamma\in\{x,y,z\}^*$, we define a $\bbZ$-linear map
$\ell_\gamma\colon\calH_z\to\calH_z$ on words $\gamma'\in\{x,y,z\}^*$~by
\[
\ell_\gamma(\gamma')\coloneqq
\begin{cases}
\gamma'' & \text{if } \gamma'=\gamma\gamma'' \text{ for some } \gamma''\in\{x,y,z\}^*,\\
0 & \text{otherwise}.
\end{cases}
\]
\end{definition}
In particular, $\ell_1$ is the identity map, and for
$\gamma=u_1\cdots u_s\in\{x,y,z\}^*$, we have $\ell_\gamma=\ell_{u_s}\circ\cdots\circ\ell_{u_1}$.
For $\gamma\in\{x,z\}^*$, the order of composition is the reverse of that in the definition of $\partial_\gamma$.
\begin{lemma}\label{lem:Leibniz-ell}
For $u\in\{x,y,z\}$ and $w,w'\in\calH_z$, we have
\[
\ell_u(w\sh w')=\ell_u(w)\sh w'+w\sh\ell_u(w').
\]
\end{lemma}
\begin{proof}
By bilinearity, it suffices to consider words $w,w'$.
The assertion is clear if either word is empty.
Writing $w=vw_1$ and $w'=v'w_2$, we obtain
\[
\ell_u(w\sh w')=\ell_u(v(w_1\sh w')+v'(w\sh w_2))=\mathbf{1}_{u=v}(w_1\sh w')+\mathbf{1}_{u=v'}(w\sh w_2)=\ell_u(w)\sh w'+w\sh\ell_u(w').\qedhere
\]
\end{proof}
\begin{lemma}\label{lem:Xi}
Let $k\geq 1$.
For every $\beta\in z\{x,z\}^{k-1}$, we have
$\Xi_\beta\in\calH_{z,k}^0$, and every word occurring in
$\Xi_\beta$ contains exactly $q(\beta)$ occurrences of $x$.
Moreover, the family $(\Xi_\beta)_{\beta\in z\{x,z\}^{k-1}}$
is linearly independent modulo $2$.
\end{lemma}
\begin{proof}
We proceed by induction on $k$.
The assertion is clear for $k=1$, since $\Xi_z=z$ and $q(z)=0$.
Suppose that $k\geq 2$.

If $\beta\in\{z,zx\}^*$, then $\Xi_\beta=\beta$ and $q(\beta)=\#_x(\beta)$.
Otherwise, write $\beta=\beta'xx\gamma$ with $\beta'\in z\{x,z\}^*$ and $\gamma\in\{z,zx\}^*$.
By the induction hypothesis, $\Xi_{\beta'}\in\calH_{z,\lvert\beta'\rvert}^0$.
Since $\gamma y$ begins with either $y$ or $z$ and every word occurring in $x\sh\Xi_{\beta'}$ ends with either $x$ or $z$, we have $\Xi_\beta=\gamma y(x\sh\Xi_{\beta'})\in\calH_{z,k}^0$.
Moreover, by the induction hypothesis, every word occurring in $\Xi_\beta$ contains exactly $\#_x(\gamma)+1+q(\beta')=q(\beta)$ occurrences of $x$ by \eqref{eq:q-formula}.

We now prove the linear independence modulo $2$.
By \cref{lem:Leibniz-ell}, we have $\ell_u(x\sh\alpha)=\mathbf{1}_{u=x}\alpha+x\sh\ell_u(\alpha)$ for $u\in\{x,y,z\}$ and $\alpha\in\calH_z$.
In particular, since $\ell_x(\Xi_{\beta'})=0$, we have $\ell_x(x\sh\Xi_{\beta'})=\Xi_{\beta'}+x\sh\ell_x(\Xi_{\beta'})=\Xi_{\beta'}$.
Thus, for $\gamma,\gamma'\in\{z,zx\}^*$, by considering the position of the first occurrence of $y$, we obtain
\[
\ell_{\gamma yx}(\Xi_{\beta'xx\gamma'})=\ell_{\gamma yx}(\gamma'y(x\sh\Xi_{\beta'}))=\mathbf{1}_{\gamma=\gamma'}\ell_x(x\sh\Xi_{\beta'})=\mathbf{1}_{\gamma=\gamma'}\Xi_{\beta'}.
\]
We also have $\ell_{\gamma yx}(\Xi_{\gamma'})=\ell_{\gamma yx}(\gamma')=0$ for $\gamma'\neq1$.
Suppose that
\[
\sum_{\beta\in z\{x,z\}^{k-1}}c_\beta\Xi_\beta\equiv0\pmod{2}
\]
with $c_\beta\in\bbZ$.
For each $\gamma\in\{z,zx\}^*$ with $\lvert\gamma\rvert\leq k-3$, applying $\ell_{\gamma yx}$ to both sides yields
\[
\sum_{\substack{\beta'\in z\{x,z\}^*\\
\lvert\beta'\rvert=k-2-\lvert\gamma\rvert}}
c_{\beta'xx\gamma}\Xi_{\beta'}\equiv0\pmod{2}.
\]
By the induction hypothesis, all the coefficients $c_{\beta'xx\gamma}$ are even.
It follows that
\[
0\equiv\sum_{\beta\in\{z,zx\}^*, \ \lvert\beta\rvert=k}c_\beta\Xi_\beta=\sum_{\beta\in\{z,zx\}^*, \ \lvert\beta\rvert=k}c_\beta\beta\pmod{2}.
\]
Since the words in the last sum are distinct, all the remaining coefficients are also even.
This completes the proof.
\end{proof}
For $k\geq 0$ and $\alpha\in\calH_{z,k}^0$, we consider the following two conditions.
\begin{align}
&\text{No word occurring in $\alpha$ with odd coefficient contains $xx$ or $yy$ or ends in $yx$.}\tag{A}\label{eq:condition-A}\\
&x\sh\ell_{\gamma y}(\alpha)\equiv0\pmod{2}\qquad\text{for }\gamma\in\{x,y,z\}^*.\tag{B}\label{eq:condition-B}
\end{align}
Clearly, both conditions are preserved under addition and subtraction.

Condition \eqref{eq:condition-A} will be used in computing $\partial_x^2(\alpha)$ modulo $2$.
Applying $\ell_x$ to \eqref{eq:condition-B}, we obtain
\[
0\equiv\ell_x(x\sh\ell_{\gamma y}(\alpha))=\ell_{\gamma y}(\alpha)+x\sh\ell_{\gamma yx}(\alpha)\pmod{2},
\]
and hence
\begin{equation}\label{eq:ell-y}
\ell_{\gamma y}(\alpha)\equiv x\sh\ell_{\gamma yx}(\alpha)\pmod{2}\qquad\text{for }\gamma\in\{x,y,z\}^*.
\end{equation}
It follows that no word occurring in $\alpha$ with odd coefficient ends in $yz^j$ for any $j\geq 0$.
Indeed, if $\gamma yz^j$ occurred in $\alpha$ with odd coefficient, then $z^j$ would occur in $\ell_{\gamma y}(\alpha)$ with odd coefficient, contradicting \eqref{eq:ell-y}, since every word occurring on the right-hand side of \eqref{eq:ell-y} contains at least one $x$.
Thus, every word occurring in $\alpha$ with odd coefficient and containing at least one $x$ ends in $xz^j$ for some $j\geq 0$.
\begin{lemma}\label{lem:Xi-conditions}
For every $\beta\in z\{x,z\}^*$, $\Xi_\beta$ satisfies
\eqref{eq:condition-A} and \eqref{eq:condition-B}.
\end{lemma}
\begin{proof}
We proceed by induction on $\lvert\beta\rvert$.
If $\beta\in\{z,zx\}^*$, then the assertion is clear since $\Xi_\beta=\beta$.
Otherwise, write $\beta=\beta'xx\gamma$ with $\beta'\in z\{x,z\}^*$ and $\gamma\in\{z,zx\}^*$, so that $\Xi_\beta=\gamma y(x\sh\Xi_{\beta'})$.

We first verify \eqref{eq:condition-B}.
For any $\gamma'\in\{x,y,z\}^*$ and $\alpha\in\calH_z$, repeated application of the identity
$\ell_u(x\sh\alpha)=\mathbf{1}_{u=x}\alpha+x\sh\ell_u(\alpha)$ gives
\[
\ell_{\gamma'y}(x\sh\alpha)
=x\sh\ell_{\gamma'y}(\alpha)
+\sum_{\gamma'=\gamma_1x\gamma_2}\ell_{\gamma_1\gamma_2y}(\alpha).
\]
On the other hand, we have\footnote{We omit the proof of associativity of the shuffle product in general. The only case needed here follows readily from the recursive definition by induction on word length.}
\[
x\sh(x\sh\alpha)=(x\sh x)\sh\alpha=2(x^2\sh\alpha)\equiv0\pmod{2}.
\]
Thus, by the induction hypothesis, we obtain
\[
x\sh\ell_{\gamma'y}(x\sh\Xi_{\beta'})=x\sh(x\sh\ell_{\gamma'y}(\Xi_{\beta'}))+\sum_{\gamma'=\gamma_1x\gamma_2}x\sh\ell_{\gamma_1\gamma_2y}(\Xi_{\beta'})\equiv0\pmod{2}.
\]
Since $\gamma$ contains no $y$, we have
\[
\ell_{\gamma'y}(\Xi_\beta)=
\begin{cases}
x\sh\Xi_{\beta'} & \text{if } \gamma'=\gamma,\\
\ell_{\gamma''y}(x\sh\Xi_{\beta'}) & \text{if } \gamma'=\gamma y\gamma'',\\
0 & \text{otherwise}.
\end{cases}
\]
It follows that $x\sh\ell_{\gamma'y}(\Xi_\beta)\equiv0\pmod{2}$ in all cases.

We next verify \eqref{eq:condition-A}.
By the induction hypothesis, every word occurring in $\Xi_{\beta'}$ with odd coefficient contains neither $xx$ nor $yy$ and does not end in $yx$.
Inserting an $x$ immediately before or after an existing $x$ yields the same word.
Thus, the terms in $x\sh\Xi_{\beta'}$ containing $xx$ cancel modulo $2$.

A new occurrence of $yy$ can arise only at the junction of $\gamma y$ and $x\sh\Xi_{\beta'}$.
However, by the induction hypothesis \eqref{eq:condition-B} with $\gamma'=1$, we have
\[
\ell_y(x\sh\Xi_{\beta'})=x\sh\ell_y(\Xi_{\beta'})\equiv0\pmod{2}.
\]
Hence no word occurring in $\Xi_\beta$ with odd coefficient contains $yy$.

Finally, inserting an $x$ into a word not ending in $yx$ can produce a word ending in $yx$ only by appending it to a word ending in $y$.
This is impossible since $\Xi_{\beta'}\in\calH_{z,\lvert\beta'\rvert}^0$ by \cref{lem:Xi}.
Thus, \eqref{eq:condition-A} also holds.
\end{proof}
For $t\in\{x,z\}$ and $u,v\in\{x,y,z\}$, let $\partial_t^{u,v}$ denote the operator obtained by replacing the endpoints $x,y$ in the definition of $\partial_t$ by $u,v$, respectively.
In particular, $\partial_t^{x,y}=\partial_t$.

\begin{lemma}\label{lem:endpoints}
For $t\in\{x,z\}$ and $u,u',v\in\{x,y,z\}$, we have
\begin{align}
\partial_t^{u',v}-\partial_t^{u,v}
&=\sum_{v'\in\{x,y,z\}}
(\mathbf{1}_{\{u,v'\}=\{y,t\}}-\mathbf{1}_{\{u',v'\}=\{y,t\}})\ell_{v'},\label{eq:left-endpoint}\\
\ell_u\circ\,\partial_t^{u,v}
&=\partial_t^{u,v}\circ\ell_u.\label{eq:commutativity-ell}
\end{align}
In particular, $\partial_t^{u',v}-\partial_t^{u,v}$ is a derivation with respect to the shuffle product.
\end{lemma}
\begin{proof}
Changing the left endpoint affects only the coefficient corresponding to the deletion of the first letter.
This proves \eqref{eq:left-endpoint}, and the last assertion follows from \cref{lem:Leibniz-ell}.

Both sides of \eqref{eq:commutativity-ell} vanish on words of length at most one.
For $v'\in\{x,y,z\}$ and $w\in\{x,y,z\}^*$, we have
\[
\partial_t^{u,v}(u'v'w)
=(\mathbf{1}_{\{u',v'\}=\{y,t\}}-\mathbf{1}_{\{u,u'\}=\{y,t\}})v'w
+u'\partial_t^{u',v}(v'w).
\]
Hence
\begin{align*}
\ell_u(\partial_t^{u,v}(u'v'w))&=\mathbf{1}_{u=v'}\left(\mathbf{1}_{\{u',v'\}=\{y,t\}}-\mathbf{1}_{\{u,u'\}=\{y,t\}}\right)w+\mathbf{1}_{u=u'}\partial_t^{u',v}(v'w)=\mathbf{1}_{u=u'}\partial_t^{u,v}(v'w)\\
&=\partial_t^{u,v}(\ell_u(u'v'w)).
\end{align*}
This proves the assertion.
\end{proof}
By \eqref{eq:left-endpoint}, we have $\partial_t^{y,y}=\partial_t+\mathbf{1}_{t=x}\ell_y-\ell_t$.
Thus, $\partial_t^{y,y}$ is a derivation with respect to the shuffle product by \cref{lem:basic_for_linearmaps} \eqref{eq:Leibniz} and \cref{lem:Leibniz-ell}.
Since $\partial_t^{y,y}(x)=0$, we obtain
\begin{equation}\label{eq:partial-yy}
\partial_t^{y,y}(x\sh\alpha)=x\sh\partial_t^{y,y}(\alpha)\qquad\text{for }\alpha\in\calH_z.
\end{equation}
\begin{lemma}\label{lem:partial-conditions}
Let $k\geq1$ and let $\alpha\in\calH_{z,k}^0$ satisfy \eqref{eq:condition-A} and \eqref{eq:condition-B}.
Then $\partial_t(\alpha)$ also satisfies \eqref{eq:condition-A} and \eqref{eq:condition-B} for each $t\in\{x,z\}$.
Moreover, we have
\begin{equation}\label{eq:partial-square}
\Const(\alpha)\equiv0,\qquad\partial_x^2(\alpha)\equiv\ell_{yx}(\alpha)\pmod{2}.
\end{equation}
\end{lemma}
\begin{proof}
We first verify \eqref{eq:condition-B} for $\partial_t(\alpha)$.
For $u,u'\in\{x,y,z\}$, it follows from \eqref{eq:commutativity-ell} and \eqref{eq:left-endpoint} that
\[
\ell_u\circ\,\partial_t^{u',y}-\partial_t^{u,y}\circ\ell_u=\ell_u\circ(\partial_t^{u',y}-\partial_t^{u,y})=\sum_{v\in\{x,y,z\}}(\mathbf{1}_{\{u,v\}=\{y,t\}}-\mathbf{1}_{\{u',v\}=\{y,t\}})\ell_{vu}.
\]
For $\gamma\in\{x,y,z\}^*$, writing $\gamma y=u_1\cdots u_s$ and putting $u_0=x$, we obtain
\begin{align*}
\ell_{\gamma y}\circ\,\partial_t-\partial_t^{y,y}\circ\ell_{\gamma y}&=\sum_{i=1}^s
\ell_{u_{i+1}\cdots u_s}\circ
(\ell_{u_i}\circ\,\partial_t^{u_{i-1},y}
-\partial_t^{u_i,y}\circ\ell_{u_i})
\circ\ell_{u_1\cdots u_{i-1}}\\
&=\sum_{i=1}^s\sum_{v\in\{x,y,z\}}
(\mathbf{1}_{\{u_i,v\}=\{y,t\}}-\mathbf{1}_{\{u_{i-1},v\}=\{y,t\}})
\ell_{u_1\cdots u_{i-1}vu_i\cdots u_s}.
\end{align*}
Since $u_s=y$, every term on the right-hand side is an integer multiple of $\ell_{\gamma'y}$ for some $\gamma'\in\{x,y,z\}^*$.
Thus, by \eqref{eq:condition-B} for $\alpha$ and \eqref{eq:partial-yy}, we obtain
\[
x\sh\ell_{\gamma y}(\partial_t(\alpha))\equiv x\sh\partial_t^{y,y}(\ell_{\gamma y}(\alpha))=\partial_t^{y,y}(x\sh\ell_{\gamma y}(\alpha))\equiv0\pmod{2}.
\]
This proves \eqref{eq:condition-B} for $\partial_t(\alpha)$.

We next verify \eqref{eq:condition-A} for $\partial_t(\alpha)$.
Recall that if the two letters adjacent to a letter coincide, then the coefficient corresponding to the deletion of that letter is zero.
Thus, no new occurrence of $xx$ or $yy$ arises from deletion.

It remains to show that no word occurring in $\partial_t(\alpha)$ with odd coefficient ends in $yx$.
We may assume that $k\geq3$.
By \eqref{eq:condition-A} for $\alpha$ and the fact that $\alpha\in\calH_{z,k}^0$, a new ending $yx$ can arise only by deleting the $z$ from a word ending in $yxz$ or $yzx$.
Let $\gamma\in\{x,y,z\}^*$ with $\lvert\gamma\rvert=k-3$.
Since no word occurring in $\alpha$ with odd coefficient contains $xx$ or ends in $y$, we may write $\ell_{\gamma yx}(\alpha)\equiv cz\pmod{2}$ for some $c\in\bbZ$.
It follows from \eqref{eq:ell-y} that
\[
\ell_{\gamma y}(\alpha)
\equiv x\sh\ell_{\gamma yx}(\alpha)
\equiv c(x\sh z)=c(xz+zx)\pmod{2}.
\]
Thus, the coefficients of $\gamma yxz$ and $\gamma yzx$ in $\alpha$ are congruent modulo $2$.
Since $\partial_x$ never deletes $z$ and the coefficients corresponding to the deletion of the indicated $z$ by $\partial_z$ are $1$ and $-1$, respectively, we obtain $\ell_{\gamma yx}(\partial_x(\alpha))\equiv0$, $\ell_{\gamma yx}(\partial_z(\alpha))\equiv c-c=0\pmod{2}$.
This proves \eqref{eq:condition-A} for $\partial_t(\alpha)$.

We now prove \eqref{eq:partial-square}.
If a word occurring in $\alpha$ with odd coefficient contained no $z$, then it would be an alternating word in $x,y$ beginning with $y$ and ending in $x$, since $\alpha\in\calH_{z,k}^0$ and \eqref{eq:condition-A} holds.
Such a word necessarily ends in $yx$, contradicting \eqref{eq:condition-A}.
Hence $\Const(\alpha)\equiv0\pmod{2}$.

To prove the second congruence in \eqref{eq:partial-square}, it suffices to consider a word $w$ occurring in $\alpha$ with odd coefficient.
Write $w=w_0zw_1z\cdots zw_r$, $w_0,\dots,w_r\in\{x,y\}^*$, where $r\geq1$ by the preceding argument.
By \eqref{eq:condition-A}, each nonempty $w_i$ is an alternating word in $x,y$.

Since $\partial_x^{u,v}$ never deletes $z$, we have
\[
\partial_x^{u,v}(\beta z\gamma)
=\partial_x^{u,z}(\beta)z\gamma+\beta z\partial_x^{z,v}(\gamma)
\]
for $u,v\in\{x,y,z\}$ and $\beta,\gamma\in\calH_z$.
Applying $\partial_x^{u,v}$ once more, we obtain
\begin{align*}
(\partial_x^{u,v})^2(\beta z\gamma)
&=(\partial_x^{u,z})^2(\beta)z\gamma
+2\partial_x^{u,z}(\beta)z\partial_x^{z,v}(\gamma)
+\beta z(\partial_x^{z,v})^2(\gamma)\\
&\equiv(\partial_x^{u,z})^2(\beta)z\gamma
+\beta z(\partial_x^{z,v})^2(\gamma)\pmod{2}.
\end{align*}
Repeated application of this congruence yields
\begin{align*}
\partial_x^2(w)
&\equiv(\partial_x^{x,z})^2(w_0)zw_1z\cdots zw_r\\
&\quad+\sum_{i=1}^{r-1}w_0z\cdots z(\partial_x^{z,z})^2(w_i)z\cdots zw_r\\
&\quad+w_0z\cdots zw_{r-1}z(\partial_x^{z,y})^2(w_r)\pmod{2}.
\end{align*}
On the other hand, by the definition of $\ell_{yx}$, we have
\[
\ell_{yx}(w)=\ell_{yx}(w_0)zw_1z\cdots zw_r.
\]
Thus, it suffices to show that
\begin{align*}
(\partial_x^{z,z})^2(w_i)&\equiv0\pmod{2}\qquad\text{for }i\in[r-1],\\
(\partial_x^{z,y})^2(w_r)&\equiv0\pmod{2},\\
(\partial_x^{x,z})^2(w_0)&\equiv\ell_{yx}(w_0)\pmod{2}.
\end{align*}

First, let $i\in[r-1]$ and write $w_i=u_1\cdots u_s$.
Both endpoints of $w_i$ are $z$.
If $s\geq2$, then
\[
\partial_x^{z,z}(u_1\cdots u_s)=u_2\cdots u_s-u_1\cdots u_{s-1},
\]
since the two letters adjacent to each interior letter coincide.
Thus, if $s\geq3$, we have
\[
(\partial_x^{z,z})^2(u_1\cdots u_s)=u_3\cdots u_s-2u_2\cdots u_{s-1}+u_1\cdots u_{s-2}\equiv0\pmod{2},
\]
where we have used $u_{j+2}=u_j$ for $j\in[s-2]$.
If $s\leq2$, the same congruence follows immediately from
$\partial_x^{z,z}(1)=\partial_x^{z,z}(x)=\partial_x^{z,z}(y)=0$.

Next, since $w$ ends in either $x$ or $z$ and does not end in $yx$, we have $w_r\in\{1,x\}$.
Hence $(\partial_x^{z,y})^2(w_r)=0$.

Finally, write $w_0=u_1\cdots u_s$.
If $s\geq1$, then $u_1=y$ and the left endpoint is $x$.
Thus, only the deletion of the last letter contributes, and we have $\partial_x^{x,z}(u_1\cdots u_s)=-u_1\cdots u_{s-1}$.
Consequently, if $s\geq2$, then $(\partial_x^{x,z})^2(u_1\cdots u_s)=u_1\cdots u_{s-2}=u_3\cdots u_s=\ell_{yx}(u_1\cdots u_s)$,
where the second equality follows from $u_{j+2}=u_j$.
If $s\leq1$, both sides vanish.
This completes the proof.
\end{proof}
\begin{lemma}\label{lem:phi-injective}
Let $k\geq1$ and let $\alpha\in\calH_{z,k}^0$ satisfy \eqref{eq:condition-A} and \eqref{eq:condition-B}.
If $\varphi_{w'}(\alpha)\equiv0\pmod{2}$ for every $w'\in z\{x,z\}^{k-1}$, then $\alpha\equiv0\pmod{2}$.
\end{lemma}
\begin{proof}
We proceed by induction on $k$.
The case $k=1$ follows from $\calH_{z,1}^0=\bbZ z$ and $\varphi_z(z)=1$.
Suppose that $k\geq2$.
For $t\in\{x,z\}$ and $w'\in z\{x,z\}^{k-2}$, we have $\varphi_{w'}(\partial_t(\alpha))=\varphi_{w't}(\alpha)\equiv0\pmod{2}$.
By \cref{lem:partial-conditions}, we may apply the induction hypothesis to $\partial_x(\alpha)$ and $\partial_z(\alpha)$, obtaining $\partial_x(\alpha)\equiv\partial_z(\alpha)\equiv0\pmod{2}$.
It follows from \eqref{eq:ell-y} with $\gamma=1$ and \eqref{eq:partial-square} that
\[
\ell_y(\alpha)\equiv x\sh\ell_{yx}(\alpha)
\equiv x\sh\partial_x^2(\alpha)\equiv0\pmod{2}.
\]

It remains to show that, for any homogeneous element $\alpha'\in\calH_z$ of positive degree,
\[
\ell_y(\alpha')\equiv\partial_x(\alpha')\equiv\partial_z(\alpha')\equiv0\pmod{2}
\quad\Longrightarrow\quad
\alpha'\equiv0\pmod{2}.
\]
We prove this by induction on the degree of $\alpha'$.
In degree one, $\ell_y(\alpha')\equiv0\pmod{2}$ gives $\alpha'\equiv c_x x+c_z z\pmod{2}$ with $c_x,c_z\in\bbZ$.
Then $c_t\equiv\partial_t(\alpha')\equiv0\pmod{2}$ for $t\in\{x,z\}$.

Suppose that the degree is at least two.
Since $\ell_y(\alpha')\equiv0\pmod{2}$, we may write
\[
\alpha'\equiv x\alpha_x+z\alpha_z\pmod{2},
\qquad \alpha_x\coloneqq\ell_x(\alpha'),\quad \alpha_z\coloneqq\ell_z(\alpha').
\]
For $u,t\in\{x,z\}$, we separate the contribution from deleting the first letter and obtain
\[
\partial_t(u\alpha_u)=\mathbf{1}_{u=t}y\ell_y(\alpha_u)+u\partial_t^{u,y}(\alpha_u).
\]
Hence
\[
0\equiv\partial_t(\alpha')
\equiv x\partial_t(\alpha_x)+y\ell_y(\alpha_t)+z\partial_t^{z,y}(\alpha_z)\pmod{2}.
\]
Comparing the terms beginning with $y$ for $t=x,z$, we obtain
$\ell_y(\alpha_x)\equiv\ell_y(\alpha_z)\equiv0\pmod{2}$.
Since $\partial_x^{z,y}=\partial_x+\ell_y$ and $\partial_z^{z,y}=\partial_z-\ell_y$ by \eqref{eq:left-endpoint}, comparing the terms beginning with $x$ and $z$ now gives
\[
\partial_t(\alpha_x)\equiv\partial_t(\alpha_z)\equiv0\pmod{2}\qquad\text{for }t\in\{x,z\}.
\]
The induction hypothesis yields $\alpha_x\equiv\alpha_z\equiv0\pmod{2}$, and hence $\alpha'\equiv0\pmod{2}$.
Taking $\alpha'=\alpha$ completes the proof.
\end{proof}

\begin{proof}[Proof of \cref{prop:construction}]
Fix $w\in z\{x,z\}^{k-2}x$ and put $q\coloneqq q(w)$.
Since $w$ ends in $x$, we have $q\geq1$.
Consider the sums
\[
\alpha=\sum_{\beta\in z\{x,z\}^{k-1}, \ q(\beta)\geq q}\epsilon_\beta\cdot\Xi_\beta
\]
with $\epsilon_\beta\in\{0,1\}$.
By \cref{lem:Xi,lem:Xi-conditions}, each such $\alpha$ belongs to $\calH_{z,k}^0$ and satisfies \eqref{eq:condition-A} and \eqref{eq:condition-B}.
Moreover, every word occurring in $\alpha$ contains at least $q$ occurrences of $x$.

We first show that
\begin{equation}\label{eq:q(w)<q}
\varphi_{w'}(\alpha)\equiv0\pmod{2}
\qquad\text{for }w'\in z\{x,z\}^{k-1}\text{ with }q(w')<q.
\end{equation}
As in the discussion following \cref{def:Xi}, we decompose $w'$ into blocks $z$, $zx$, and $xx$ from right to left.
To compute $\partial_{w'}(\alpha)$, we process the blocks from right to left, applying $\partial_z$, $\partial_z\circ\,\partial_x$, $\partial_x^2$ for the blocks $z$, $zx$, and $xx$, respectively.
Since $\partial_z$ never deletes $x$, the first operator deletes no $x$ and the second deletes at most one.
By \cref{lem:partial-conditions}, both \eqref{eq:condition-A} and \eqref{eq:condition-B} hold at every stage.
Thus, for each block $xx$, we may use \eqref{eq:partial-square} to replace $\partial_x^2$ by $\ell_{yx}$ modulo $2$.
This operator also deletes at most one $x$.
Since there are exactly $q(w')$ blocks of length two, every word occurring in $\partial_{w'}(\alpha)$ with odd coefficient must contain at least $q-q(w')$ occurrences of $x$.
For $q(w')<q$, this is impossible since $\partial_{w'}(\alpha)$ has degree zero.
This proves the desired congruence.

Put $M\coloneqq\#\{\beta\in z\{x,z\}^{k-1}:q(\beta)\geq q\}$.
By the linear independence in \cref{lem:Xi}, the $2^M$ choices of the $\epsilon_\beta$ give pairwise distinct sums $\alpha$ modulo $2$.
For each such sum, consider the parities of the $M$ integers
\[
\varphi_{w'}(\alpha)\qquad\text{for }w'\in z\{x,z\}^{k-1} \text{ with } q(w')\geq q.
\]
If two sums give the same parities, then they do so for all $w'\in z\{x,z\}^{k-1}$ by \eqref{eq:q(w)<q}.
Applying \cref{lem:phi-injective} to their difference, we see that the two sums are congruent modulo $2$.
Thus all $2^M$ possible choices of parities occur.
In particular, we may choose $\alpha$ so that
\[
\varphi_{w'}(\alpha)\equiv\mathbf{1}_{w'=w}\pmod{2}\qquad\text{for }w'\in z\{x,z\}^{k-1}.
\]

Replace each coefficient of $\alpha$ by its residue in $\{0,1\}$ and denote the resulting element again by $\alpha$.
By \eqref{eq:condition-A}, no word occurring in $\alpha$ contains $xx$.
Moreover, since $q\geq1$, every such word ends in $xz^j$ for some $j\geq0$ by the observation following \eqref{eq:ell-y}.
Hence $\alpha\in W_{k,q}$.

If $\lvert w'\rvert<k$, then $\partial_{w'}(\alpha)$ has positive degree and satisfies \eqref{eq:condition-A} and \eqref{eq:condition-B} by repeated application of \cref{lem:partial-conditions}.
Thus, by \eqref{eq:partial-square}, $\varphi_{w'}(\alpha)=\Const(\partial_{w'}(\alpha))\equiv0\pmod{2}$.

If $\lvert w'\rvert>k$, then $\partial_{w'}(\alpha)=0$ for degree reasons.
Also, $\varphi_{w'}(\alpha)=0$ whenever $w'$ begins with $x$ by \cref{lem:basic_for_linearmaps} \eqref{eq:phi-zero}.
We have therefore shown that
\[
\varphi_{w'}(\alpha)\equiv\mathbf{1}_{w'=w}\pmod{2}\qquad\text{for }w'\in\{x,z\}^*.
\]

Finally, since $w$ ends in $x$, we have $\varphi_{w'}(\partial_z(\alpha))=\varphi_{w'z}(\alpha)\equiv0\pmod{2}$ for $w'\in z\{x,z\}^{k-2}$.
By \cref{lem:partial-conditions,lem:phi-injective}, we obtain $\partial_z(\alpha)\equiv0\pmod{2}$.
To obtain an exact equality over $\bbZ$, put
\[
w^\sharp\coloneqq\sum_{j=0}^k(-1)^j z^j\sh\partial_z^j(\alpha).
\]
Since $w^\sharp\equiv\alpha\pmod{2}$, we still have
$\varphi_{w'}(w^\sharp)\equiv\mathbf{1}_{w'=w}\pmod{2}$ for every $w'\in\{x,z\}^*$.

The operator $\partial_z$ preserves $\calH_z^0$ and creates no new occurrence of $xx$.
Since it never deletes $x$, it also preserves the number of occurrences of $x$ and the property that only $z$'s occur after the last $x$.
Thus $\partial_z^j(\alpha)\in W_{k-j,q}$ for $0\leq j\leq k$.
Inserting $j$ copies of $z$ preserves these properties and restores the length to $k$.
Hence $z^j\sh\partial_z^j(\alpha)\in W_{k,q}$ for every $j$, so $w^\sharp\in W_{k,q}$.
Since $\partial_z(z^j)=z^{j-1}$ for $j\geq1$ and $\partial_z^{k+1}(\alpha)=0$, it follows from \cref{lem:basic_for_linearmaps} \eqref{eq:Leibniz} that
\[
\partial_z(w^\sharp)=\sum_{j=1}^k(-1)^j z^{j-1}\sh\partial_z^j(\alpha)+\sum_{j=0}^{k-1}(-1)^j z^j\sh\partial_z^{j+1}(\alpha)=0.
\]
This completes the proof.
\end{proof}
\appendix
\section{}
\subsection{Convergence of multiple zeta values}\label{appendix:convergence}
\begin{proof}[Proof of \cref{lem:harmonic}]
Take a nonnegative integer $a$ such that $2^a\leq N<2^{a+1}$.
Since
\[
H_{2^{a+1}-1}=\sum_{i=0}^a\sum_{2^i\leq n<2^{i+1}}\frac{1}{n}\leq \sum_{i=0}^a\sum_{2^i\leq n<2^{i+1}}\frac{1}{2^i}=a+1,
\]
we obtain
\[
0\leq \frac{(H_{N-1})^k}{N}\leq\frac{(a+1)^k}{2^a}\xrightarrow{a\to\infty}0.\qedhere
\]
\end{proof}
\begin{lemma}
For every nonempty admissible index $\bk=(k_1,\dots, k_r)$, the infinite series defining $\zeta(\bk)$ converges.
\end{lemma}
\begin{proof}
By \cref{lem:harmonic}, we have $(H_n)^{r+1}\leq n$ for all sufficiently large $n$.
Hence, for such $n$, we have
\[
\sum_{\substack{0<n_1<\cdots<n_r\\n_r=n}}
\frac{1}{n_1^{k_1}\cdots n_r^{k_r}}
\leq\frac{(H_{n-1})^{r-1}}{n^2}
\leq\frac{1}{nH_{n-1}H_n}
=\frac{1}{H_{n-1}}-\frac{1}{H_n}.
\]
The assertion follows by summing over $n$, since the sum on the right telescopes.
\end{proof}
\subsection{A proof of duality via connected sums}\label{appendix:duality}
We present the proof of \cref{prop:duality} due to Seki and Yamamoto \cite{SekiYamamoto2019}.

For indices $\bk=(k_1,\dots, k_r)$ and $\bl=(l_1,\dots, l_s)$, we define the \emph{connected sum} $Z(\bk;\bl)\in\bbR\cup\{+\infty\}$~by
\[
Z(\bk;\bl)\coloneqq\sum_{\substack{0<n_1<\cdots<n_r \\ 0<m_1<\cdots <m_s}}\frac{1}{n_1^{k_1}\cdots n_r^{k_r}}\cdot\frac{n_r!\cdot m_s!}{(n_r+m_s)!}\cdot\frac{1}{m_1^{l_1}\cdots m_s^{l_s}}.
\]
Here, we adopt the convention that $n_0=m_0=0$ and that an empty product is equal to $1$.
Thus, for every admissible index $\bk$, we have $Z(\bk;\varnothing)=Z(\varnothing;\bk)=\zeta(\bk)$.
If $\bk$ is not admissible, both connected sums diverge to $+\infty$.
The symmetry $Z(\bk;\bl)=Z(\bl;\bk)$ is immediate from the definition.

\begin{lemma}[Transport relations]
If $\bk\neq\varnothing$, then
\[
Z(k_1,\dots, k_{r-1}, k_r+1; l_1,\dots, l_s)=Z(k_1,\dots, k_r; l_1,\dots, l_s, 1).
\]
If $\bl\neq\varnothing$, then
\[
Z(k_1,\dots, k_r, 1; l_1,\dots, l_s)=Z(k_1,\dots, k_r; l_1,\dots, l_{s-1}, l_s+1).
\]
\end{lemma}
\begin{proof}
By symmetry, it suffices to prove the first identity.
This follows from the telescoping identity
\begin{align*}
\frac{1}{n_r}\cdot\frac{n_r!\cdot m_s!}{(n_r+m_s)!}&=\frac{1}{n_r}\sum_{m_{s+1}=m_s+1}^{\infty}\left(\frac{n_r!\cdot(m_{s+1}-1)!}{(n_r+m_{s+1}-1)!}-\frac{n_r!\cdot m_{s+1}!}{(n_r+m_{s+1})!}\right)\\
&=\sum_{m_{s+1}=m_s+1}^{\infty}\frac{n_r!\cdot m_{s+1}!}{(n_r+m_{s+1})!}\cdot\frac{1}{m_{s+1}}.\qedhere
\end{align*}
\end{proof}
\begin{proof}[Proof of \cref{prop:duality}]
Let $\bk\in\bbI_k$.
As illustrated by the example
\[
Z(3;\varnothing)=Z(2;1)=Z(1;1,1)=Z(\varnothing; 1,2),
\]
which proves $\zeta(3)=\zeta(1,2)$, we successively apply the transport relations $k$ times to move the index from the left to the right.
By the definition of $\bk^{\dagger}$, we obtain
\[
\zeta(\bk)=Z(\bk;\varnothing)=\cdots=Z(\varnothing;\bk^{\dagger})=\zeta(\bk^{\dagger}).\qedhere
\]
\end{proof}
The last step is easier to see if we write $\bk=(\{1\}^{a_1-1},b_1+1,\dots,\{1\}^{a_h-1},b_h+1)$ with positive integers $a_1,\dots, a_h, b_1,\dots, b_h$.
Here, $\{1\}^m$ denotes a string of $m$ consecutive $1$'s.
Since $\sfw(\bk)=y^{a_1}x^{b_1}\cdots y^{a_h}x^{b_h}$, we have $\bk^{\dagger}=(\{1\}^{b_h-1},a_h+1,\dots,\{1\}^{b_1-1},a_1+1)$.
\subsection{A proof of \cref{lem:basic_for_linearmaps} \eqref{eq:Leibniz}}\label{appendix:Leibniz}
We give a proof of \eqref{eq:Leibniz} different from that of Hirose and Sato \cite{HiroseSato2020}.
Our proof uses the recursive definition of the shuffle product and \cref{lem:Leibniz-ell,lem:endpoints}.

\begin{proof}[Proof of \eqref{eq:Leibniz}]
Fix $t\in\{x,z\}$.
We prove the more general identity
\[
\partial_t^{u',v}(w\sh w')=\partial_t^{u',v}(w)\sh w'+w\sh\partial_t^{u',v}(w')
\]
for all $u',v\in\{x,y,z\}$.
By bilinearity, it suffices to consider words $w,w'$.
We proceed by induction on $\lvert w\rvert+\lvert w'\rvert$.
The assertion is clear if either word is empty.
Otherwise, both sides are homogeneous of positive degree.
Since $\alpha=\sum_{u\in\{x,y,z\}}u\ell_u(\alpha)$ for every $\alpha\in\calH_z$ with zero constant term, it suffices to show that their images under $\ell_u$ coincide for each $u\in\{x,y,z\}$.

Fix such a letter $u$.
By \cref{lem:endpoints}, $\partial_t^{u',v}-\partial_t^{u,v}$ is a derivation with respect to the shuffle product.
Hence the difference between the two sides is unchanged if we replace $u'$ by $u$.
By \cref{lem:endpoints} \eqref{eq:commutativity-ell}, \cref{lem:Leibniz-ell}, and the induction hypothesis, we have
\begin{align*}
\ell_u(\partial_t^{u,v}(w\sh w'))&=\partial_t^{u,v}(\ell_u(w\sh w'))=\partial_t^{u,v}(\ell_u(w)\sh w'+w\sh\ell_u(w'))\\
&=\ell_u(\partial_t^{u,v}(w))\sh w'+\ell_u(w)\sh\partial_t^{u,v}(w')+\partial_t^{u,v}(w)\sh\ell_u(w')+w\sh\ell_u(\partial_t^{u,v}(w'))\\
&=\ell_u(\partial_t^{u,v}(w)\sh w'+w\sh\partial_t^{u,v}(w')).
\end{align*}
Taking $u'=x$ and $v=y$ gives \eqref{eq:Leibniz}.
\end{proof}
\subsection*{Use of AI}
ChatGPT (OpenAI, GPT-6.3 Astra Pro) was used for mathematical discussions and English-language editing.
The final manuscript and all mathematical arguments were written and independently verified by the author, who takes full responsibility for the content.

\end{document}